\documentclass[a4paper,12pt,reqno]{amsart}
\usepackage[utf8]{inputenc}

\usepackage[margin=1in]{geometry}

\title{Boundary determination for a variable index gas giant manifold}
\author{Joonas Ilmavirta and Antti Kykkänen}
\date{February 2025}

\usepackage{graphicx,mathtools,amsmath,amssymb,amsthm,url}

\usepackage[hidelinks]{hyperref}

\date{\today}

\newtheorem{theorem}{Theorem}
\newtheorem{lemma}[theorem]{Lemma}
\newtheorem{remark}[theorem]{Remark}
\newtheorem{definition}[theorem]{Definition}

\newcommand{\R}{\mathbb{R}}

\newcommand{\der}{\mathrm{d}}

\DeclareMathOperator{\diam}{diam}

\newcommand{\indexinterval}{[0,2)}
\newcommand{\eps}{\varepsilon}
\newcommand{\df}{\varphi}
\newcommand{\length}[1]{\ell_{#1}}

\newcommand{\abs}[1]{\left\lvert#1\right\rvert}
\newcommand{\mato}[1]{\hat{#1}}

\begin{document}

\begin{abstract}
We show that the boundary distance function determines the boundary values of a variable index in gas giant geometry. The proof relies on estimates for Hausdorff dimension at singular boundary points, and only continuity is required of the metric in the interior.
\end{abstract}

\maketitle

\section{A non-smooth variation on gas giant geometry}

Previously~\cite{dHIKM2024} a gas giant metric built out of a Riemannian manifold $(M,\bar g)$ with boundary meant $g=\rho^{-\alpha}\bar g$ for a constant index $\alpha\in(0,2)$ and a boundary defining function~$\rho$.
We relax this definition by allowing~$\alpha$ to be a continuous function that may vanish and also allowing other bounded non-smoothness.
We allow the boundary blow-up to be quasiconformal instead of just conformal.
Smooth variable exponents were considered in~\cite{ColinDeVerdiereDietzeTrelat2026}.

This geometry is called so because it models the propagation of acoustic waves on gas giant planets~\cite{dHIKM2024}.
The index~$\alpha$ can be derived from the equation of state, and for any polytrope we have $\alpha=1$ \cite{dHIKM2024}.
Deviations from the highly idealized polytropic equation of state are to be expected, and the index being non-constant could be caused by e.g. depth-dependence in the chemical composition of the gas varying with latitude~\cite{Li2017,Ingersoll2017}.
Travel times between surface points can be found by computing temporal cross correlations of noise between the two points.
This is a standard method in time--distance helioseismology~\cite{Duvall1993} and has even been used for the Earth~\cite{ShapiroCampillo2004}, even though on our home planet it is more common to follow individual cleaner wavefronts from earthquakes rather than the messier waves caused by stochastic noise.
Noise correlations have also been used in the theory of passive imaging in inverse problems~\cite{HLOS18,GP16,CdV09}.
The index~$\alpha$ corresponds to the scaling law between time and physical distance as will become evident in our proofs below, and even bi-Lipschitz errors in travel time measurements do not matter.
Therefore satellite monitoring of gas giant planets can indeed give access to the travel time data we assume as the starting point, and finding how or whether the index varies would deepen our understanding of gas giant planets.

\begin{definition}[Gas giant metric]
\label{def:gg}
Let $(M,\bar g)$ be a smooth, connected Riemannian manifold with boundary.
A \emph{non-smooth gas giant metric} is a metric of the form
\begin{equation}
g(p)=\rho(p)^{-\alpha(p)}\mato g(p),
\end{equation}
whose ingredients are as follows:
\begin{enumerate}
\item 
$\mato g$ is a continuous metric tensor field on~$M$ so that for some constant $C\geq1$ we have
\begin{equation}
C^{-2}\bar g
\leq
\mato g
\leq
C^2\bar g
\end{equation}
on~$TM$.
\item
$\rho\colon M\to[0,\infty)$ is a boundary defining function: a smooth function so that $\partial M = \{\rho = 0\}$ 
and $\der\rho \neq 0$ at~$\partial M$.
\item
$\alpha\colon M\to\indexinterval$ is a continuous function.
\end{enumerate}
\end{definition}

We make the standing assumption that $n\coloneqq\dim(M)\geq2$.

Given any of the three metric tensors, the length of a (say, locally $\bar g$-Lipschitz) curve~$\gamma$ and the induced notion of distance are defined in the usual way by integrating~$\abs{\dot\gamma}$.
The metrics~$\bar g$ and~$\mato g$ can be seen as the smooth and rough reference metric, respectively.
They are quasiconformal to each other, whereas~$\mato g$ is conformal to~$g$.
In a fully smooth setting one may set them equal.

In the definition~$\alpha$ and~$\rho$ are continuous with respect to the original topology of~$M$, which coincides with that induced by~$d_{\bar g}$.
The metrics~$g$, $\mato g$, and~$\bar g$ all give rise to the same topology by Lemma~\ref{lma:same-topology}, and therefore they agree on the notion of continuity of~$\alpha$.
We point out that we do not assume~$M$ to be compact or even complete with respect to any of the metrics, and global existence of minimizing geodesics is not crucial.
See Remark~\ref{rmk:complete} for completeness.

If we want to find the structure of a gas giant planet from boundary measurements, a natural first question within this variable index model is whether the index~$\alpha$ can be uniquely determined at the boundary.
We prove that the values of~$\alpha$ at the boundary~$\partial M$ are indeed uniquely determined by measurements of boundary distances:

\begin{theorem}
\label{thm:main}
Let $(M,\bar g)$ be a connected $n$-dimensional Riemannian manifold with boundary.
Let~$g_1$ and~$g_2$ be two non-smooth gas giant metrics based on it (with any $\rho_i$, $\mato g_i$, and~$\bar g_i$ for $i=1,2$), as in Definition~\ref{def:gg}.
If
\begin{equation}
\label{eq:thm:equal-distances}
d_{g_1}(p,q)
=
d_{g_2}(p,q)
\quad\text{for all }
p,q\in \partial M
,
\end{equation}
then
\begin{equation}
\alpha_1
=
\alpha_2
\quad\text{on } \partial M.
\end{equation}
\end{theorem}

This boundary determination result follows from the behavior of local Hausdorff distances:

\begin{theorem}
\label{thm:loc-dim}
Let $(M,g)$ be a non-smooth gas giant manifold of dimension~$n$ as in Definition~\ref{def:gg}.
The local Hausdorff dimension of~$\partial M$ at a boundary point~$p$ (see Definition~\ref{def:loc-dim}) is
\begin{equation}
\label{eq:thm:loc-dim}
\dim_p(\partial M,d_g|_{\partial M\times\partial M})
=
\frac{2(n-1)}{2-\alpha(p)}.
\end{equation}
\end{theorem}

Notice that in the claim above the distance~$d_g$ of all of~$M$ is restricted to the boundary.
This is very different from restricting the Riemannian metric~$g$ to the boundary and taking the induced notion of distance.
Due to the nature of gas giant geometry, the latter distance would be infinite between any two distinct boundary points where $\alpha>0$.

All geodesics between boundary points therefore go through the interior.
It is noteworthy that the dimension only depends on the boundary values of~$\alpha$ although the distance on~$\partial M$ does depend on the interior values of~$\alpha$ as well.

\subsection{Related literature}

Gas giant metrics and their geometric inverse problems were introduced in~\cite{dHIKM2024}, where in particular the boundary distance for a constant exponent~$\alpha$ was shown to be locally bi-Lipschitz equivalent to a snowflake of a smooth boundary metric, yielding an explicit boundary Hausdorff dimension formula. This work also established uniqueness results for geometric inverse problems and
injectivity of the geodesic X-ray transform on functions. The tomography of one-forms was subsequently studied
in~\cite{IlmavirtaKykkanenSatukangas2026}.

The analysis of waves and the Laplace--Beltrami operator in gas giant geometry has developed in several directions. Weyl asymptotics were established for constant exponents~\cite{ColinDeVerdiereDietzeDeHoopTrelat2024} and later for variable boundary exponents~\cite{ColinDeVerdiereDietzeTrelat2026}. The concentration of eigenfunctions near the boundary and quantitative estimates for this concentration were studied
in~\cite{DietzeRead2024,Dietze2025Critical,Dietze2026Convergence}. A transition calculus for $0$-pseudodifferential operators was developed in~\cite{Yin2026}, yielding asymptotic expansions for eigenvalues and eigenfunctions under truncation near the boundary. Boundary observability and observability from moving localized observations were addressed in~\cite{deHoopKykkanenTrelat2026Boundary,deHoopKykkanenTrelat2026Moving}.

From a probabilistic perspective, mean first escape times of Brownian motion on gas giant surfaces were studied in~\cite{GellRedmanGodfriedTzouTzou2026}, revealing distinct asymptotic behavior as the truncation approaches the boundary.

In the case $\alpha=2$ the distance to the boundary is infinite, but upon renormalizing the distance one can define and solve inverse problems in this limiting case, too~\cite{GGSU19}.

The present work extends the constant-exponent dimension argument of~\cite{dHIKM2024} to continuous variable exponents and allows for very non-smooth metrics; all previous gas giant manifolds have been smooth in the interior.
The dimension comparisons used here are standard consequences of the behavior of Hausdorff dimension under H\"older maps; see, for example,~\cite[Section~1.7]{BuragoBuragoIvanov2001}.

Inverse problems with~$C^{1,1}$ and~$C^k$ Riemannian metrics have also been studied in geodesic tomography~\cite{IlmavirtaKykkanen2023,IlmavirtaKykkanen2024,IlmavirtaKykkanenLam2023,KMS-nonsmooth}.
Metrics of even lower regularity have been considered in the Calder\'on problem~\cite{AstalaPaivarinta2006,CaroRogers2016}.
We do not attempt listing all inverse problems in low regularity; we merely point to a few examples.

For a theory of abstract metric geometry and continuous Riemannian metrics, we refer the reader to~\cite{BuragoBuragoIvanov2001,Bur15}.
Geometric function theory has led to the study of conformal blow-ups of the Euclidean metric near the boundary of a domain~\cite{BKR98,BK02,KS13}.
Of these~\cite{KS13} comes particularly close our Theorem~\ref{thm:loc-dim}, but they do not give the dimension at a point or a clean formula like~\eqref{eq:thm:loc-dim}, although the corresponding results are easily derived from their work.
The more substantial points of novelty in our work are the non-trivial topology with a non-smooth, non-Euclidean and non-complete reference geometry.

\subsection{Acknowledgements}

JI was supported by the Research Council of Finland (Flagship of Advanced Mathematics for Sensing, Imaging and Modelling grant 359208; Centre of Excellence of Inverse Modelling and Imaging grant 353092; and other grants 351665, 351656, 358047, 360434) and a Väisälä project grant by the Finnish Academy of Science and Letters.
AK was supported by the corporate members of the
GeoMathematical Imaging Group at Rice University.
We thank Maarten V. de Hoop for several discussions on the physics and mathematics of gas giant planets.

AI tools were only used for drawing illustrations, bibliography management, and final proofreading.
All thoughts and texts are completely human-generated.

\section{Distance and dimension}

We have gathered the tools we employ in the main proofs and some of the basic features of our geometry in this section.

\subsection{Distance}

\begin{lemma}
\label{lma:normal-integral}
Take any $p\in\partial M$ and let~$\gamma_\eps$ be the unit speed $\bar g$-geodesic of length $\eps>0$ starting at~$p$ in the direction $\bar g$-normal to~$\partial M$.
Denote
\begin{equation}
\begin{split}
\alpha_+
&=
\max_{t\in[0,\eps]}\alpha(\gamma_\eps(t))
\qquad\text{and}\\
F&=
\inf_{t\in(0,\eps]}t^{-1}\rho(\gamma_\eps(t))
.
\end{split}
\end{equation}
Then $\alpha_+<2$ and $F>0$ and
\begin{equation}
\length{g}(\gamma_\eps)
\leq
CF^{-\alpha_+/2}
\frac{\eps^{1-\alpha_+/2}}{1-\alpha_+/2}
\end{equation}
for small enough $\eps>0$.
\end{lemma}

\begin{proof}
By compactness of the geodesic segment $\alpha_+<2$.
By the definition of a boundary defining function 
$F>0$ for small enough $\eps>0$.
With $\rho(\gamma(t))\geq Ft$, a simple computation gives
\begin{equation}
\length{g}(\gamma_\eps)
=
\int_0^\eps \abs{\dot\gamma_\eps}_g\,\der t
\leq
CF^{-\alpha_+/2}
\int_0^\eps t^{-\alpha_+/2}\,\der t
\end{equation}
and the claim follows.
\end{proof}


\begin{lemma}
\label{lma:distance}
For a non-smooth gas giant manifold $(M,g)$ as in Definition~\ref{def:gg} the distance between any two points $p,q\in M$, including boundary points, is well defined and finite.
\end{lemma}

\begin{proof}
To see that the $g$-distance is finite, it suffices to find a continuous curve of finite length between any pair of points $p,q \in M$.
We do this in the case $p,q\in\partial M$; other cases are easier and can be inferred from the proof.

Take the $\bar g$-normal $\bar g$-geodesic~$\gamma_p$ of such a length $\eps>0$ from~$p$ that $p_\eps\coloneqq\gamma_p(\eps)$ is well defined and lies in $M\setminus\partial M$.
By $\max_{t\in[0,\eps]}\alpha(\gamma_p(t))<2$ and Lemma~\ref{lma:normal-integral} this segment has finite $g$-length.
The same construction and estimate can be repeated for~$q$.

The interior points~$p_\eps$ and~$q_\eps$ can be joined by a smooth curve~$\sigma$ on the open and connected manifold $M\setminus\partial M$.
On the compact trace of~$\sigma$ the metric~$g$ is bi-Lipschitz to~$\bar g$, so $\length{g}(\sigma)<\infty$.
The concatenation of~$\gamma_p$, $\sigma$, and the reversal of~$\gamma_q$ is a curve of finite length joining~$p$ to~$q$, so $d_g(p,q)<\infty$.
\end{proof}

We will return to the existence of minimizers later.
This would be more straightforward with compactness or smoothness, but neither of these properties is essential.

\begin{lemma}
\label{lma:alpha-g-order}
Let~$g_i$ be the Riemannian metrics of Theorem~\ref{thm:main} with $\rho_1=\rho_2$ and $\mato g_1=\mato g_2$.
If
\begin{equation}
\label{eq:alpha1<2}
\alpha_1
\leq
\alpha_2
\end{equation}
in an open set $U\subset M$, then there is an open set $U'\subset U$ containing $U\cap\partial M$ so that
\begin{equation}
g_1(p)
\leq
g_2(p)
\end{equation}
for all $p\in U'\setminus\partial M$
in the sense of quadratic forms.
\end{lemma}

\begin{proof}
Choose $U'=\rho^{-1}([0,1))\cap U$. Then $\rho(p) < 1$ for all $p \in U'$, so
\begin{equation}
\rho(p)^{-\alpha_1(p)}
\leq
\rho(p)^{-\alpha_2(p)}
\end{equation}
on~$U'$.
The claim follows by a straightforward computation.
\end{proof}

When a metric tensor is only continuous, even small metric balls may fail to be geodesically convex.
To remedy this and to be able to convert fiberwise estimates on metric tensors to distance estimates, we will use a weaker form of convexity:

\begin{lemma}
\label{lma:convex-buffer-zone}
Let $(M,g)$ be a non-smooth gas giant manifold as in Definition~\ref{def:gg} and let $p\in M$ be any point, interior or boundary.
For small enough $R>0$ there is $r\in(0,R)$ and $\delta>0$ so that the following hold:
\begin{enumerate}
\item If~$\sigma$ is a curve with endpoints $q,q'\in B_{\bar g}(p,r)$ and $\length{\bar g}(\sigma)<d_{\bar g}(q,q')+\delta$, then $\sigma\subset B_{\bar g}(p,R)$.
\item If~$\sigma$ is a curve with endpoints $q,q'\in B_{\bar g}(p,r)$ and $\length{g}(\sigma)<d_g(q,q')+\delta$, then $\sigma\subset B_{\bar g}(p,R)$.
\end{enumerate}
\end{lemma}

\begin{proof}
By the triangle inequality the first property holds when $3r+\delta<R$, which is easy to arrange.
Therefore we need only focus on the second property.

Let us first consider an interior point $p\in M\setminus\partial M$.
Choose $R>0$ so that $\bar B_{\bar g}(p,R)$ is compact and contained in $M\setminus\partial M$.
Because~$\alpha$ and~$\rho$ are $\bar g$-continuous and~$\rho$ only vanishes on the boundary, we have the bounds
\begin{equation}
\label{eq:local-bounds-int}
\begin{split}
&0\leq\alpha_-\leq\alpha(q)\leq\alpha_+<2
\qquad\text{and}\\
&0<a\leq \rho(q)\leq A
\end{split}
\end{equation}
for all $q\in \bar B_{\bar g}(p,R)$.
Therefore as quadratic forms the Riemannian metrics~$\bar g$ and~$g$ are uniformly comparable on $TB_{\bar g}(p,R)$:
\begin{equation}
\label{eq:barg-g-loc-biLip}
E^{-2}\bar g
\leq
g
\leq
E^2\bar g
\end{equation}
for some $E=E(\alpha_-,\alpha_+,a,A,C)\geq1$.

We choose $r=\frac14E^{-2}R\in(0,R)$ and $\delta=\frac12E^{-1}R\in(0,R)$.
To show that for any two points $q,q'$ in the smaller ball $B_{\bar g}(p,r)$ every $\delta$-almost $\length{g}$-minimizing curve stays within $\bar B_{\bar g}(p,R)$ we need two statements:
\begin{enumerate}
\item
The unique $\length{\bar g}$-minimizer~$\gamma$ has $\length{g}(\gamma)\leq E \length{\bar g}(\gamma)<\frac12E^{-1}R$, so $\length{g}(\sigma)<E^{-1}R$.
\item
Any curve~$\gamma$ that joins $q,q'$ and does not stay within $B_{\bar g}(p,R)$ has to traverse the annulus $B_{\bar g}(p,R)\setminus B_{\bar g}(p,r)$ in both directions, so
\begin{equation}
\length{g}(\gamma)
\geq
\length{g}(\gamma\cap B_{\bar g}(p,R))
\geq
E^{-1}\length{\bar g}(\gamma\cap B_{\bar g}(p,R))
\geq
E^{-1}2(R-r)
\geq
E^{-1}R
.
\end{equation}
The last estimate follows from our choice of~$r$.
Therefore~$\sigma$ stays within $B_{\bar g}(p,R)$.
\end{enumerate}

Second, take any boundary point $p\in\partial M$.
The two steps of the proof will be the same as in the interior case, but with more complicated estimates.
Take any $R_0>0$ so that $\bar B_{\bar g}(p,R_0)\subset M$ is $\bar g$-compact and $\rho\leq1$ in this ball and the boundary normal coordinates of~$\bar g$ are valid.
We will pick $R\in(0,R_0]$, but we need some estimates before we can make the choice.

We write the boundary normal coordinates of $q\in \bar B_{\bar g}(p,R_0)$ as $(x(q),\pi(q))$, where~$x$ stands for the $\bar g$-distance to the boundary and~$\pi$ projects to the $\bar g$-nearest boundary point.
Given $r\in(0,R_0)$, we define a ``flat hat on the small ball'' by
\begin{equation}
H_r
=
x^{-1}(r)\cap\pi^{-1}(\pi(B_{\bar g}(p,r)))
.
\end{equation}
This set and the following construction of a curve~$\gamma$ are illustrated in Figure~\ref{fig:hat}.

\begin{figure}[t]
\centering\includegraphics{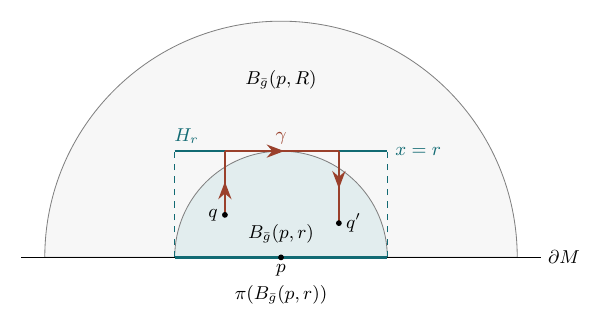}
\caption{An illustration of the set~$H_r$ and the construction of a short curve with it as used in the proof of Lemma~\ref{lma:convex-buffer-zone}.}
\label{fig:hat}
\end{figure}
We will use some curves that stay within~$H_r$, so we need to estimate its diameter with respect to the restriction of the Riemannian metric~$\bar g$ to the hypersurface $\{x=r\}$.

On the $\bar g$-compact set $\bar B_{\bar g}(p,R_0)\subset M$ we have with some constants $\alpha_-,\alpha_+,F,G$ the bounds
\begin{equation}
\label{eq:local-bounds-bdy}
\begin{split}
&0\leq\alpha_-\leq\alpha(q)\leq\alpha_+<2
,\\
&0<Fd_{\bar g}(\partial M,q)\leq\rho(q)\leq1
,\qquad\text{and}\\
&\diam_{\bar g}^{\{x=r\}}(H_r)\leq Gr
\end{split}
\end{equation}
for all $q\in \bar B_{\bar g}(p,R_0)$.
It follows from the last one that
\begin{equation}
\label{eq:hat-in-big-ball}
d_{\bar g}(p,z)
<
R
\end{equation}
for all $z\in H_r$ whenever
\begin{equation}
\label{eq:hat-fits}
r<(1+G)^{-1}R
.
\end{equation}
This ensures that~$H_r$ is compactly contained in $B_{\bar g}(p,R)$, so that our next construction does not leave the ball.

Take then any $q,q'\in B_{\bar g}(p,r)$.
They can be joined by a curve~$\gamma$ that goes $\bar g$-normally (to the boundary) up to distance~$r$ from the boundary from both~$q$ and~$q'$, and joins them at this level.
The $\bar g$-length of the middle segment can be chosen to be less than~$Gr$ by~\eqref{eq:local-bounds-bdy}, and the $g$-length is at most $C(Fr)^{-\alpha_+/2}$ times that length.
The two normal segments each have their length bounded by Lemma~\eqref{lma:normal-integral} with $\eps=r$.
Combining these ingredients, we can bound the total $g$-length as
\begin{equation}
\length{g}(\gamma)
\leq
Kr^{1-\alpha_+/2}
\end{equation}
with $K=CF^{-\alpha_+/2}[2(1-\alpha_+/2)^{-1}+G]$.

If a curve~$\gamma$ joining $q,q'\in B_{\bar g}(p,r)$ does not stay within $\bar B_{\bar g}(p,R)$, by $\rho\leq1$ its length satisfies
\begin{equation}
\length{g}(\gamma)
\geq
\length{g}(\gamma\cap B_{\bar g}(p,R))
\geq
C^{-1}\length{\bar g}(\gamma\cap B_{\bar g}(p,R))
\geq
2C^{-1}(R-r)
.
\end{equation}
The desired property then follows once we have
\begin{equation}
\label{eq:boundary-weak-convexity}
Kr^{1-\alpha_+/2}
+\delta
<
2C^{-1}(R-r)
.
\end{equation}
Choosing $r=\delta=(C^{-1}K^{-1}R)^{(1-\alpha_+/2)^{-1}}$, both~\eqref{eq:hat-fits} and~\eqref{eq:boundary-weak-convexity} are indeed satisfied for small enough~$R$.
\end{proof}

\begin{lemma}
\label{lma:same-topology}
The topologies induced by the metrics $g,\mato g,\bar g$ in Definition~\ref{def:gg} all give rise to the same topology on~$M$.
\end{lemma}

\begin{figure}[t]
\centering\includegraphics[width=0.8\linewidth]{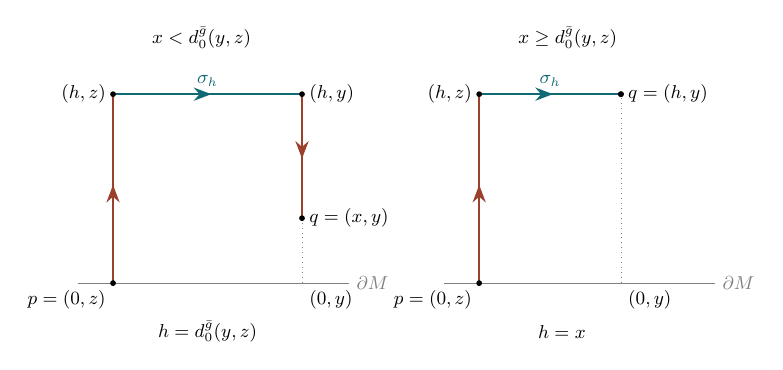}
\caption{The construction of a sufficiently short curve between a boundary point~$p$ and a nearby point~$q$ in the proof of Lemma~\ref{lma:same-topology}.}
\label{fig:quasigeodesic}
\end{figure}

\begin{proof}
We start by noticing that~$d_{\mato g}$ and~$d_{\bar g}$ are globally bi-Lipschitz by assumption and therefore share the topology.
It therefore suffices to compare the topologies 
induced by~$d_{\bar g}$ and~$d_g$.

To localize the discussion, we prove that all points $p\in M$ have sufficiently small balls nested between the two topologies; see~\eqref{eq:nbhd-bases-interior} and~\eqref{eq:nbhd-bases-boundary} below.
This is exactly the same as showing that the neighborhood filter of~$p$ is the same in the two topologies.

By Lemma~\ref{lma:convex-buffer-zone} there are radii $0<r<R$ so that all almost-minimizers between points of $B_{\bar g}(p,r)$ stay within $B_{\bar g}(p,R)$.
Because we want estimates for distances, we may let $\delta\to0$ in that lemma.
Therefore establishing fiberwise estimates between the metric tensors gives estimates between the distances.

Suppose first $p\in M\setminus\partial M$.
We will prove that
\begin{equation}
\label{eq:nbhd-bases-interior}
\begin{split}
B_g(p,\eps)
&\subset
B_{\bar g}(p,E\eps)
\qquad\text{and}\\
B_{\bar g}(p,\eps)
&\subset
B_{g}(p,E\eps)
\end{split}
\end{equation}
for all $\eps\in(0,E^{-1}r)$.
The second estimate follows directly from~\eqref{eq:barg-g-loc-biLip}.
For the first one, suppose $q\notin B_{\bar g}(p,E\eps)$.
Therefore any curve~$\gamma$ joining~$p$ to~$q$ satisfies
\begin{equation}
\length{g}(\gamma)
\geq
\length{g}(\gamma\cap B_{\bar g}(p,R))
\geq
E^{-1}\length{\bar g}(\gamma\cap B_{\bar g}(p,R))
\geq
\eps
\end{equation}
and so $d_g(p,q)\geq\eps$ and $q\notin B_g(p,\eps)$.
This verifies the first half, and the neighborhood filters at~$p$ agree indeed.

Suppose then $p\in\partial M$.
Choosing $\alpha_1=0$ and $\alpha_2=\alpha$ in Lemma~\ref{lma:alpha-g-order} gives that for a neighborhood~$U$ of~$p$ we have $\mato g\leq g$ and therefore $\bar g\leq C^2 g$ on~$TU$.
We use Lemma~\ref{lma:convex-buffer-zone} and, if necessary, shrink~$R$ so that $B_{\bar g}(p,R)\subset U$.
This gives
\begin{equation}
\label{eq:barg<g-boundary}
d_{\bar g}(p,q)
\leq
C
d_{g}(p,q)
\qquad
\text{for all }q\in B_{\bar g}(p,r)
.
\end{equation}
The reverse estimate will be more complicated and will use the local bounds $0\leq\alpha_-\leq\alpha\leq\alpha_+<2$.

We use boundary normal coordinates of~$\bar g$, writing $q = (x,y)$ and $p = (0,z)$. The metric~$\bar g$ can be restricted to the hypersurface at distance $h \in [0,r)$ from the boundary. We denote the induced distance along this hypersurface by~$d^{\bar g}_h$. As in the proof of Lemma~\ref{lma:convex-buffer-zone}, there is a constant $F > 0$ so that $\rho(t,y) \geq Ft$ for any $t \geq 0$ once~$R$ is small enough.

Choose $h = \max\{x,d^{\bar g}_0(y,z)\}$.
We connect $p = (0,z)$ to $(h,z)$ by a $\bar g$-geodesic $\bar g$-normal to the boundary.
Then we connect $(h,z)$ to $(h,y)$ by a $\bar g$-geodesic~$\sigma_h$ of the hypersurface $\{x = h\}$, and finally we connect $(h,y)$ to $q = (x,y)$ along a $\bar g$-geodesic $\bar g$-normal to the boundary.
This last segment collapses to a point when $h=x$.
Denote the resulting curve by~$\gamma$.
This construction is illustrated in Figure~\ref{fig:quasigeodesic}.

At depth $t > 0$, we have $Ft \leq \rho < 1$ and $\alpha \leq \alpha_+ < 2$.
Using $d^{\bar g}_h\leq2d^{\bar g}_0$ for small $h>0$ and Lemma~\ref{lma:normal-integral}, we can estimate the segments of~$\gamma$ separately to get
\begin{equation}
d_g(p,q)
\leq
\length{g}(\gamma)
\leq
CF^{-\alpha_+/2}
\frac{2}{1-\alpha_+/2}h^{1-\alpha_+/2}
+
2C(Fh)^{-\alpha_+/2}d^{\bar g}_0(y,z)
.
\end{equation}
By the choice of~$h$, we have $d^{\bar g}_0(y,z) \leq h$%
, so
\begin{equation}
\label{eqn:estimating-filters}
d_g(p,q)
\leq
CF^{-\alpha_+/2}
\left(
\frac{2}{1-\alpha_+/2}
+
2
\right)
h^{1-\alpha_+/2}
.
\end{equation}
By smoothness of boundary normal coordinates we have $h\lesssim d_{\bar g}(p,q)$, so for some constant~$D$ depending on the other constants, we have
\begin{equation}
\label{eq:g<barg-boundary}
d_g(p,q) \leq Dd_{\bar g}(p,q)^{1-\frac{\alpha_+}{2}}
\quad
\text{for all } q \in B_{\bar g}(p,r).
\end{equation}
Unlike at interior points, the estimate can only be H\"older, not Lipschitz.

Combining~\eqref{eq:barg<g-boundary} and~\eqref{eq:g<barg-boundary} with the interior point argument above gives
\begin{equation}
\label{eq:nbhd-bases-boundary}
\begin{split}
B_g(p,\eps)
&\subset
B_{\bar g}(p,C\eps)
\qquad\text{and}\\
B_{\bar g}(p,\eps)
&\subset
B_{g}(p,D\eps^{1-\alpha_+/2})
\end{split}
\end{equation}
for small enough $\eps>0$.
Therefore the neighborhood filters agree again.
\end{proof}

\begin{remark}
\label{rmk:complete}
If~$M$ is $\bar g$-compact, there is a $\length{g}$-minimizing curve between any two points.
By Lemma~\ref{lma:same-topology} this makes~$M$ also compact with respect to~$d_g$.
In the compact length space $(M,d_g)$ a $\length{g}$-minimizing curve exists between any two points by~\cite[Theorems 2.5.23 \& 2.5.28]{BuragoBuragoIvanov2001}.

Assuming $\bar g$-completeness is not sufficient to guarantee $g$-completeness.
Consider the Euclidean half plane $M=[0,\infty)\times\R$ with $\bar g=\mato g$ the (complete) Euclidean metric.
With the boundary defining function $\rho(x,y)=xe^{y^2}$ the sequence $z_k=(1,k)$ is $g$-Cauchy but has no limit, so $g$-completeness fails.
Compactness may well be replaced by suitable uniform estimates for $\rho$, but we do not pursue that direction.

As the metric is only continuous, even local uniqueness of geodesics need not hold~\cite{HartmanLUG, SSGLR}.
This, however, is not an issue for our proofs.
\end{remark}

\subsection{Dimension}

For the definition of the $s$-dimensional Hausdorff measure of a metric space see e.g.~\cite[Definition~1.7.7]{BuragoBuragoIvanov2001}.

\begin{definition}
\label{def:dim}
Let $(M,d)$ be a metric space. Its Hausdorff dimension is
\begin{equation}
\dim(M,d)
=
\inf
\{
s \geq 0
:
\mathcal{H}^s(M,d) = 0
\}
\end{equation}
where $\mathcal{H}^s(M,d)$ denotes the $s$-dimensional Hausdorff measure of~$M$.
\end{definition}

\begin{definition}
\label{def:loc-dim}
Let $(M,d)$ be a metric space and $p\in M$.
The Hausdorff dimension $\dim_p(M,d)$ at~$p$ is the infimum of all $\dim(U,d|_{U\times U})$ over all neighborhoods $U\subset M$ of~$p$.
\end{definition}

The Hausdorff dimension of a smooth Riemannian manifold of dimension~$n$ is~$n$ both globally and at each point.
In gas giant geometry the boundary blow-up increases the dimension.

To simplify argumentation later, we define the function $\df\colon\indexinterval\to[n-1,\infty)$ by
\begin{equation}
\df(\alpha)
\coloneqq
\frac{2(n-1)}{2-\alpha}
.
\end{equation}
This is a strictly increasing diffeomorphism.
While this function depends on the dimension~$n$, we consider it a fixed constant and drop it from our notation.
This function appears on the right-hand side of~\eqref{eq:thm:loc-dim}.

We record two results on Hausdorff dimension, one on gas giants with constant~$\alpha$ and the other one on general behavior.

\begin{lemma}
\label{lma:constant-dimension}
If~$\alpha$ is a constant function, then the Hausdorff dimension of~$\partial M$ at every point $p\in\partial M$ is~$\df(\alpha)$.
\end{lemma}

\begin{proof}
This is the global Hausdorff dimension of the boundary of a compact gas giant manifold with constant $\alpha>0$ by~\cite[Proposition 15]{dHIKM2024}.
The case $\alpha=0$ is trivial.

The proof of the cited proposition is local, so compactness is unimportant; the manifold can be modified into a compact one outside any given small open set.
\end{proof}

\begin{lemma}[{see e.g.~\cite[Proposition~1.7.19(3)]{BuragoBuragoIvanov2001}}]
\label{lma:dimension-Lipschitz}
A Lipschitz map between metric spaces does not increase Hausdorff dimension.
\end{lemma}

\section{Proofs of the theorems}

\begin{proof}[Proof of Theorem~\ref{thm:loc-dim}]
Let~$U$ be any precompact neighborhood of~$p$.
Define the constants $\alpha_\pm
=\pm\max_{\bar U}(\pm\alpha)$ and define the gas giant metrics
$g_\pm=\rho^{-\alpha_\pm}\bar g$.
The corresponding distances are denoted by~$d_\pm$, and that of~$g$ by~$d$.
Because $\alpha_-\leq\alpha\leq\alpha_+$ in~$U$, Lemma~\ref{lma:alpha-g-order} gives a comparison of the metric tensors on~$TU'$ for some possibly smaller neighborhood $U'\subset U$ of~$p$.

We apply Lemma~\ref{lma:convex-buffer-zone} to three pairs of metrics under the constraint $B_{\bar g}(p,R)\subset U'$:
$g$ with~$\bar g$
and
$g_\pm$ with~$\bar g$.
Each comes with their pair of radii $(r,R)$, and we pick the smallest ones.
We get
\begin{equation}
C^{-1}
d_-(q,q')
\leq
d(q,q')
\leq
C
d_+(q,q')
\qquad\text{for all }q,q'\in B_{\bar g}(p,r)
.
\end{equation}
Therefore the identity maps
\begin{equation}
(B_{\bar g}(p,r)\cap\partial M,d_+)
\to
(B_{\bar g}(p,r)\cap\partial M,d)
\to
(B_{\bar g}(p,r)\cap\partial M,d_-)
\end{equation}
are Lipschitz continuous.
Lemmas~\ref{lma:constant-dimension} and~\ref{lma:dimension-Lipschitz} then take us to
\begin{equation}
\label{eq:dimension-sandwich}
\df(\alpha_-)
\leq
\dim_p(\partial M,d)
\leq
\df(\alpha_+),
\end{equation}
where $\alpha_\pm=\alpha_\pm(U)$ depend on the choice of~$U$.

We then choose the neighborhoods $U_\eps=B_{\bar g}(p,\eps)$ for $\eps>0$.
By continuity $\alpha_\pm(U_\eps)\to\alpha(p)$ as $\eps\to0$.
The function~$\df$ is continuous, so~\eqref{eq:dimension-sandwich} leaves us with
\begin{equation}
\dim_p(\partial M,d)
=
\df(\alpha(p)),
\end{equation}
as claimed.
\end{proof}

\begin{proof}[Proof of Theorem~\ref{thm:main}]
By assumption~\eqref{eq:thm:equal-distances} the spaces $(\partial M,d_{g_1})$ and $(\partial M,d_{g_2})$ are isometric.
Therefore they have the same Hausdorff dimension at each point.
The claim then follows from Theorem~\ref{thm:loc-dim} and the injectivity of~$\df$.
\end{proof}

\bibliographystyle{alpha}
\bibliography{references}

@misc{dHIKM2024,
      title={Geometric inverse problems on gas giants}, 
      author={Maarten V. de Hoop and Joonas Ilmavirta and Antti Kykkänen and Rafe Mazzeo},
      year={2024},
      note={arXiv:2403.05475},
      url={https://arxiv.org/abs/2403.05475}, 
}

@book{BuragoBuragoIvanov2001,
  author    = {Burago, Dmitri and Burago, Yuri and Ivanov, Sergei},
  title     = {A Course in Metric Geometry},
  series    = {Graduate Studies in Mathematics},
  volume    = {33},
  publisher = {American Mathematical Society},
  address   = {Providence, RI},
  year      = {2001}
}

@misc{IlmavirtaKykkanenSatukangas2026,
  author        = {Ilmavirta, Joonas and Kykk{\"a}nen, Antti and
                   Satukangas, Eetu},
  title         = {Tomography of 1-forms on a gas giant},
  year          = {2026},
  note        = {arXiv:2602.10322},
  url           = {https://arxiv.org/abs/2602.10322}
}

@misc{deHoopKykkanenTrelat2026Boundary,
  author        = {de Hoop, Maarten V. and Kykk{\"a}nen, Antti and
                   Tr{\'e}lat, Emmanuel},
  title         = {Boundary observability for gas giant metrics},
  year          = {2026},
  note        = {arXiv:2605.11620},
  url           = {https://arxiv.org/abs/2605.11620}
}

@misc{deHoopKykkanenTrelat2026Moving,
  author        = {de Hoop, Maarten V. and Kykk{\"a}nen, Antti and
                   Tr{\'e}lat, Emmanuel},
  title         = {Moving localized observations and {Ces{\`a}ro}
                   asymptotic observability for conservative {PDEs}},
  year          = {2026},
  note        = {arXiv:2605.11624},
  url           = {https://arxiv.org/abs/2605.11624}
}

@misc{ColinDeVerdiereDietzeDeHoopTrelat2024,
  author        = {{Colin de Verdi{\`e}re}, Yves and Dietze, Charlotte and
                   de Hoop, Maarten V. and Tr{\'e}lat, Emmanuel},
  title         = {{Weyl} formulae for some singular metrics with
                   application to acoustic modes in gas giants},
  year          = {2024},
  note        = {arXiv:2406.19734},
  url           = {https://arxiv.org/abs/2406.19734}
}

@misc{DietzeRead2024,
  author        = {Dietze, Charlotte and Read, Larry},
  title         = {Concentration of eigenfunctions on singular
                   {Riemannian} manifolds},
  year          = {2024},
  note        = {arXiv:2410.20563},
  url           = {https://arxiv.org/abs/2410.20563}
}

@misc{Dietze2025Critical,
  author        = {Dietze, Charlotte},
  title         = {The critical case for the concentration of
                   eigenfunctions on singular {Riemannian} manifolds},
  year          = {2025},
  note        = {arXiv:2510.23520},
  url           = {https://arxiv.org/abs/2510.23520}
}

@misc{Dietze2026Convergence,
  author        = {Dietze, Charlotte},
  title         = {Convergence speed for the average density of
                   eigenfunctions for singular {Riemannian} manifolds},
  year          = {2026},
  note        = {arXiv:2601.16574},
  url           = {https://arxiv.org/abs/2601.16574}
}

@misc{ColinDeVerdiereDietzeTrelat2026,
  author        = {{Colin de Verdi{\`e}re}, Yves and Dietze, Charlotte and
                   Tr{\'e}lat, Emmanuel},
  title         = {{Weyl} asymptotics for singular metrics with a
                   variable boundary degeneracy exponent},
  year          = {2026},
  note        = {arXiv:2603.15256},
  url           = {https://arxiv.org/abs/2603.15256}
}

@misc{GellRedmanGodfriedTzouTzou2026,
  author        = {Gell-Redman, Jesse and Godfried, Emanuel J{\'o}zsef and
                   Tzou, Justin and Tzou, Leo},
  title         = {Mean first escape times of {Brownian} motion on
                   asymptotically hyperbolic and gas giant metric surfaces},
  year          = {2026},
  note        = {arXiv:2603.17313},
  url           = {https://arxiv.org/abs/2603.17313}
}

@misc{Yin2026,
  author        = {Yin, Andy},
  title         = {A transition calculus for 0-pseudodifferential
                   operators with applications to gas giant geometry},
  year          = {2026},
  note        = {arXiv:2611.04191},
  url           = {https://arxiv.org/abs/2611.04191}
}

@article{IlmavirtaKykkanen2023,
  author  = {Ilmavirta, Joonas and Kykk{\"a}nen, Antti},
  title   = {{Pestov} identities and {X-ray} tomography on manifolds
             of low regularity},
  journal = {Inverse Problems and Imaging},
  volume  = {17},
  number  = {6},
  pages   = {1301--1328},
  year    = {2023},
  doi     = {10.3934/ipi.2023017}
}

@article{IlmavirtaKykkanen2024,
  author  = {Ilmavirta, Joonas and Kykk{\"a}nen, Antti},
  title   = {Tensor tomography on negatively curved manifolds
             of low regularity},
  journal = {The Journal of Geometric Analysis},
  volume  = {34},
  number  = {5},
  pages   = {147},
  year    = {2024},
  doi     = {10.1007/s12220-024-01588-8}
}

@misc{IlmavirtaKykkanenLam2023,
  author        = {Ilmavirta, Joonas and Kykk{\"a}nen, Antti and Lam, Kelvin},
  title         = {Microlocal analysis of the {X-ray} transform
                   in non-smooth geometry},
  year          = {2023},
  note        = {arXiv:2309.12702},
  url           = {https://arxiv.org/abs/2309.12702}
}

@article{AstalaPaivarinta2006,
  author  = {Astala, Kari and P{\"a}iv{\"a}rinta, Lassi},
  title   = {{Calder{\'o}n}'s inverse conductivity problem in the plane},
  journal = {Annals of Mathematics},
  volume  = {163},
  number  = {1},
  pages   = {265--299},
  year    = {2006},
  doi     = {10.4007/annals.2006.163.265}
}

@article{CaroRogers2016,
  author  = {Caro, Pedro and Rogers, Keith M.},
  title   = {Global uniqueness for the {Calder{\'o}n} problem
             with {Lipschitz} conductivities},
  journal = {Forum of Mathematics, Pi},
  volume  = {4},
  pages   = {e2},
  year    = {2016},
  doi     = {10.1017/fmp.2015.9}
}

@article{HartmanLUG,
  title={{O}n the Local Uniqueness of Geodesics},
  author={Philip Hartman},
  journal={Am. J. Math.},
  year={1950},
  volume={72(4)},
  pages={723--730}
}

@article {SSGLR,
    AUTHOR = {S\"{a}mann, Clemens and Steinbauer, Roland},
     TITLE = {On geodesics in low regularity},
   JOURNAL = {J. Phys. Conf. Ser.},
  FJOURNAL = {Journal of Physics. Conference Series},
    VOLUME = {968},
      YEAR = {2018},
     PAGES = {012010, 14},
      ISSN = {1742-6588},
   MRCLASS = {53C22 (34A36 53B30 83C10)},
  MRNUMBER = {3919953},
MRREVIEWER = {Wolfgang Hasse},
       DOI = {10.1088/1742-6596/968/1/012010},
       URL = {https://doi.org/10.1088/1742-6596/968/1/012010},
}

@misc{KMS-nonsmooth,
      title={Regularity for the Geodesic {X}-Ray Transform in Nonsmooth Geometry}, 
      author={Pieti Kirkkopelto and Miika Manu and Mikko Salo},
      year={2026},
      note={arXiv:2606.14221},
      url={https://arxiv.org/abs/2606.14221}, 
}

@article{Li2017,
  author  = {Li, Cheng and Ingersoll, Andrew and Janssen, Michael and Levin, Steven and Bolton, Scott and Adumitroaie, Virgil and Allison, Michael and Arballo, John and Bellotti, Amadeo and Brown, Shannon and Ewald, Shawn and Jewell, Laura and Misra, Sidharth and Orton, Glenn and Oyafuso, Fabiano and Steffes, Paul and Williamson, Ross},
  title   = {The distribution of ammonia on {Jupiter} from a preliminary inversion of {Juno} Microwave Radiometer data},
  journal = {Geophysical Research Letters},
  year    = {2017},
  volume  = {44},
  number  = {11},
  pages   = {5317--5325},
  doi     = {10.1002/2017GL073159}
}

@article{Ingersoll2017,
author = {Ingersoll, Andrew P. and Adumitroaie, Virgil and Allison, Michael D. and Atreya, Sushil and Bellotti, Amadeo A. and Bolton, Scott J. and Brown, Shannon T. and Gulkis, Samuel and Janssen, Michael A. and Levin, Steven M. and Li, Cheng and Li, Liming and Lunine, Jonathan I. and Orton, Glenn S. and Oyafuso, Fabiano A. and Steffes, Paul G.},
title = {Implications of the ammonia distribution on {Jupiter} from 1 to 100 bars as measured by the Juno microwave radiometer},
journal = {Geophysical Research Letters},
volume = {44},
number = {15},
pages = {7676--7685},
doi = {https://doi.org/10.1002/2017GL074277},
url = {https://agupubs.onlinelibrary.wiley.com/doi/abs/10.1002/2017GL074277},
eprint = {https://agupubs.onlinelibrary.wiley.com/doi/pdf/10.1002/2017GL074277},
year = {2017}
}

@article{Duvall1993,
  author  = {Duvall, Jr., T. L. and Jefferies, S. M. and Harvey, J. W. and Pomerantz, M. A.},
  title   = {Time--distance helioseismology},
  journal = {Nature},
  year    = {1993},
  volume  = {362},
  number  = {6419},
  pages   = {430--432},
  doi     = {10.1038/362430a0}
}

@article{ShapiroCampillo2004,
  author  = {Shapiro, N. M. and Campillo, M.},
  title   = {Emergence of broadband {Rayleigh} waves from correlations of the ambient seismic noise},
  journal = {Geophysical Research Letters},
  year    = {2004},
  volume  = {31},
  number = {7},
  pages   = {L07614},
  doi     = {10.1029/2004GL019491}
}

@article{KS13,
  author  = {Kl{\'e}n, Riku and Suomala, Ville},
  title   = {Dimension of the boundary in different metrics},
  journal = {Mathematica Scandinavica},
  volume  = {112},
  number  = {2},
  pages   = {275--301},
  year    = {2013},
  doi     = {10.7146/math.scand.a-15245},
  //note  = {arXiv:1005.1808}
}

@article{BK02,
  author  = {Bonk, Mario and Koskela, Pekka},
  title   = {Conformal metrics and size of the boundary},
  journal = {American Journal of Mathematics},
  volume  = {124},
  number  = {6},
  pages   = {1247--1287},
  year    = {2002},
  doi     = {10.1353/ajm.2002.0034}
}

@article{BKR98,
  author  = {Bonk, Mario and Koskela, Pekka and Rohde, Steffen},
  title   = {Conformal metrics on the unit ball in {E}uclidean space},
  journal = {Proceedings of the London Mathematical Society (3)},
  volume  = {77},
  number  = {3},
  pages   = {635--664},
  year    = {1998},
  doi     = {10.1112/S0024611598000586}
}

@article{Bur15,
  author  = {Burtscher, Annegret Y.},
  title   = {Length structures on manifolds with continuous {R}iemannian metrics},
  journal = {New York Journal of Mathematics},
  volume  = {21},
  pages   = {273--296},
  year    = {2015},
  url     = {http://nyjm.albany.edu/j/2015/21-12.html},
  //note  = {arXiv:1212.6962}
}

@article{GGSU19,
  author  = {Graham, C. Robin and Guillarmou, Colin and Stefanov, Plamen and Uhlmann, Gunther},
  title   = {X-ray transform and boundary rigidity for asymptotically hyperbolic manifolds},
  journal = {Annales de l'Institut Fourier},
  volume  = {69},
  number  = {7},
  pages   = {2857--2919},
  year    = {2019},
  doi     = {10.5802/aif.3339},
  //note  = {arXiv:1709.05053}
}

@article{HLOS18,
  author  = {Helin, Tapio and Lassas, Matti and Oksanen, Lauri and Saksala, Teemu},
  title   = {Correlation based passive imaging with a white noise source},
  journal = {Journal de Math{\'e}matiques Pures et Appliqu{\'e}es},
  volume  = {116},
  pages   = {132--160},
  year    = {2018},
  doi     = {10.1016/j.matpur.2018.05.001},
  //note  = {arXiv:1609.08022}
}

@book{GP16,
  author    = {Garnier, Josselin and Papanicolaou, George},
  title     = {Passive Imaging with Ambient Noise},
  publisher = {Cambridge University Press},
  address   = {Cambridge},
  year      = {2016},
  isbn      = {978-1-107-13563-5},
  doi       = {10.1017/CBO9781316471807}
}

@article{CdV09,
  author  = {{Colin de Verdi{\`e}re}, Yves},
  title   = {Semiclassical analysis and passive imaging},
  journal = {Nonlinearity},
  volume  = {22},
  number  = {6},
  pages   = {R45--R75},
  year    = {2009},
  doi     = {10.1088/0951-7715/22/6/R01},
  //note  = {arXiv:0803.2436}
}

\end{document}